\documentclass[11pt]{amsart}
\usepackage[T1]{fontenc}
\usepackage{lmodern}
\usepackage[margin=1in]{geometry}
\usepackage{amsmath,amssymb,amsthm,mathtools}
\usepackage{microtype}
\usepackage{xcolor}
\usepackage[hidelinks,hypertexnames=false]{hyperref}
\newtheorem{theorem}{Theorem}[section]

\newtheorem{lemma}[theorem]{Lemma}
\theoremstyle{definition}

\theoremstyle{plain}

\newcommand{\R}{\mathbb{R}}
\newcommand{\gk}{\gamma_k}
\newcommand{\g}{\gamma}
\newcommand{\eps}{\varepsilon}
\newcommand{\U}{U_{\alpha,\beta}}
\newcommand{\subsetsim}{\mathrel{\ooalign{\raise.4ex\hbox{$\subset$}\cr$\raise-.9ex\hbox{$\sim$}$}}}
\usepackage{hyperref}
\usepackage{cleveref}
\numberwithin{equation}{section}

\newcommand{\all}{\quad\text{for all}\quad}
\newcommand{\N}{\mathcal{N}}

\DeclareMathOperator\supp{supp }

\newcommand{\dd}[1]{\mathrm{d}{#1}}

\newtheorem{prop}[theorem]{Proposition}
\newtheorem{remark}[theorem]{Remark}
\theoremstyle{definition}
\theoremstyle{definition}

\usepackage{graphicx}

\DeclareMathOperator{\dist}{dist}

\AtBeginDocument{%
  \setlength{\abovedisplayskip}{6pt plus 2pt minus 2pt}%
  \setlength{\belowdisplayskip}{6pt plus 2pt minus 2pt}%
  \setlength{\abovedisplayshortskip}{3pt plus 2pt}%
  \setlength{\belowdisplayshortskip}{4pt plus 2pt minus 2pt}%
}
\usepackage{thm-restate}
\title{A Mizohata--Takeuchi estimate for the cubic moment curve}
\author{Hrit Roy}
\begin{document}
\begin{abstract}
   We prove a weighted refined small cap decoupling estimate for the cubic moment curve. As a consequence, we obtain a local Mizohata--Takeuchi estimate with power $R^{2/5+\varepsilon}$, improving the previous exponent $R^{11/18+\varepsilon}$ by Carbery, Li, Pang, and Yung. 
\end{abstract}
\thanks{
The author is supported by the Research Council of Finland via the project \emph{Approximate incidence geometry}, grant no. 355453.
}
\maketitle

\section{Introduction}
\subsection{Main result}
Let \(\Sigma\subset\mathbb R^n\) be a compact \(C^2\) hypersurface and let \(E_\Sigma f=(f\,\mathrm d\sigma)^\vee\) denote its Fourier extension operator, where $\sigma$ is the surface measure on $\Sigma$. The Mizohata--Takeuchi conjecture asked whether the estimate
\begin{equation}
    \label{eqn: classical MT}
     \int_{B_R}|E_\Sigma f(x)|^2w(x)\,\mathrm dx
\lesssim_\Sigma
\Bigl(\sup_{\ell\perp\Sigma}\int_\ell w\Bigr)\|f\|_{L^2}^2
\end{equation}
holds uniformly in $R\geq 1$ for all weights $w\geq 0$ and $R$-balls $B_R$.\footnote{The supremum is taken over the space of all affine lines in $\R^n$ with direction normal to $\Sigma$.} This is evidently the case when $\Sigma$ is a hyperplane. However, in a recent breakthrough work, Cairo \cite{cairo} showed that \eqref{eqn: classical MT} necessitates at least a $\log R$ blow-up for every non-flat $C^2$ hypersurface. One could still ask for the infimum $a(n;\Sigma)$ of all exponents $a$ for which the following estimate holds
\begin{equation}
    \label{eqn: MT}
    \int_{B_R}|E_\Sigma f(x)|^2w(x)\,\mathrm dx
\lesssim_{a,\Sigma} R^a
\Bigl(\sup_{\ell\perp\Sigma}\int_\ell w\Bigr)\|f\|_{L^2}^2.
\end{equation}
In a follow-up work, Cairo and Zhang \cite{cz} showed that $a(n;\Sigma)\geq \tfrac{n-1}{n+1}$ for a dense family of $C^2$ hypersurfaces in $\R^n$ in the $C^2$ topology. This exponent matches a previous positive result of Carbery, Iliopoulou, and Wang \cite{ciw}, who showed the following.
\begin{theorem}[Carbery--Iliopoulou--Wang \cite{ciw}]
    \label{thm: ciw}
    Let $\Sigma$ be a compact patch of a strictly convex $C^2$ hypersurface in $\R^n$ with non-vanishing Gaussian curvature. Then for all weights $w\geq 0$ and $R$-ball $B_R$, 
    \[
\int_{B_R}|E_\Sigma f(x)|^2w(x)\,\mathrm dx
\lesssim_{\Sigma,\eps} R^{\frac{n-1}{n+1}+\eps}
\Bigl(\sup_{\ell\perp\Sigma}\int_\ell w\Bigr)\|f\|_{L^2}^2.
\]
\end{theorem}
In this article, we study a variant of the Mizohata--Takeuchi problem for space curves with some curvature assumptions. We call a $C^n$ curve $\Gamma:[0,1]\to \R^n$ \textit{non-degenerate} or \textit{well-curved} if it satisfies 
\begin{equation}
    \label{eqn: non-degeneracy}
    \det(\Gamma'(t),\Gamma''(t),\dots,\Gamma^{(n)}(t))\neq 0\quad\text{for all}\quad t\in[0,1].
\end{equation}
The prototypical example of a non-degenerate curve is the moment curve $\Gamma(t)=(t,t^2,\dots,t^n)$, and every non-degenerate $C^{n+1}$ curve is locally a perturbation of the moment curve. Let $E_\Gamma f$ denote the Fourier extension operator associated to the curve $\Gamma$, given by
$$E_\Gamma f(x):=\int_0^1 e^{2\pi ix\cdot\Gamma(t)}f(t)\dd{t}.$$ For these curves, Carbery, Li, Pang, and Yung \cite{CLPY} proved the following in three dimensions.
\begin{theorem}[Carbery--Li--Pang--Yung \cite{CLPY}]
    \label{thm: CLPY}
    Let $\Gamma$ be a compact arc of a $C^{4}$ non-degenerate curve in $\R^3$. Then for all weights $w\geq 0$ and $R$-ball $B_R$,
    $$\int_{B_R}|E_\Gamma f(x)|^2w(x)\,\mathrm dx
\lesssim_{\Gamma,\eps} R^{11/18 +\varepsilon}
\Bigl(\sup_{H\perp\Gamma}\int_H w\Bigr)\|f\|_{L^2}^2.$$
The supremum above is taken over the space of all affine hyperplanes in $\R^3$ with normal direction tangent to $\Gamma$ at some point.
\end{theorem}
Our main result is the following improvement to their theorem for the cubic moment curve. We expect the same result to be true for any non-degenerate curve in $\R^3$. 
\begin{theorem}
    \label{thm: main}
    Let $\Gamma$ be the moment curve in $\R^3$. Then for all weights $w\geq 0$ and $R$-ball $B_R$,
    \begin{equation}
        \label{eqn: main MT}
        \int_{B_R}|E_\Gamma f(x)|^2w(x)\,\mathrm dx
\lesssim_{\Gamma,\eps} R^{2/5 + \varepsilon}
\Bigl(\sup_{H\perp\Gamma}\int_H w\Bigr)\|f\|_{L^2}^2.
    \end{equation}
\end{theorem}
The exponent $2/5$ also appears in the counterexamples of Cairo and Zhang \cite{cz}. Their Theorem 5.1 gives $C^2$ perturbations of the cubic moment curve for which the local Mizohata--Takeuchi estimate requires a loss of $R^{2/5-\eps}$ for every $\eps>0$. However, it is unclear whether there is any connection between the two exponents.
\begin{remark}\label{rmk: high dim}
    Carbery, Li, Pang and Yung \cite{CLPY} also obtained results for these curves in higher dimensions, but it has since been observed that much more elementary considerations give results which supersede them for $n\geq 4$. Indeed the $L^1\to L^\infty$ bound for $E_\Gamma$ yields exponent $1$ in all dimensions (which was also observed by Amy Tierney), and using the $L^2$ extension theorem this can be further improved to $1-\frac{2}{n(n+1)}$. Using the multilinear Fourier extension estimate for non-degenerate curves, we can obtain the exponent $1-\tfrac{1}{n}$ in all dimensions. However, the better exponent $\tfrac12$ can be obtained by a $TT^*$ argument and extending Lemma \ref{lemma: crude est} to higher dimensions. We intend to address the higher dimensional problem in a subsequent work. 
\end{remark}
\subsection*{Notation}
For non-negative quantities $A$ and $B$, we write $A\lesssim B$ if
$A\leq CB$ for an absolute constant $C$, and $A\sim B$ 
if both $A\lesssim B$ and $B\lesssim A$ hold. Subscripts indicate
dependence of the implicit constant on additional parameters. We write
$A\lessapprox B$ to mean
$A\lesssim (\log R)^c B$ for some absolute exponent $c>0$. Let $V$ denote the centred unit cube $[-1/2,1/2]^3$. Given a weight $w\geq 0$, we write
\[
  w(X):=\int_{X} w(x)\,\mathrm{d}x.
\]
For the curve $\Gamma$, we denote
\[
  H(w):=\sup_{\substack{t\in[0,1]\\ b\in\mathbb R}}
  w\bigl(\{x\in\mathbb R^3:|x\cdot\Gamma'(t)-b|\leq 1\}\bigr),
  \qquad H(X):=H(\mathbf{1}_X).
\]
\subsection{Proof strategy}
The key ingredient used in the proof of Theorem \ref{thm: CLPY} is a refined decoupling inequality for \textit{canonical caps} of $\Gamma$. By canonical caps we mean boxes of size $R^{-1/3}\times R^{-2/3}\times R^{-1}$ centred at $\Gamma(t)$ with sides pointing along $\Gamma'(t),\,\Gamma''(t),\,\Gamma'''(t)$ respectively. Write a canonical cap of the form $\theta=c_\theta+\mathcal{L}_\theta V$, where $c_\theta$ is the centre of $\theta$ and  $\mathcal{L}_\theta$ is a linear transformation. We define $\theta^*:=\mathcal{L}_\theta^{-T}V$. A dual box of $\theta$ is any box $T$ belonging to a fixed family of essentially disjoint lattice translates of $\theta^*$. Given such a box $T$, we denote its corresponding cap by $\theta(T)$. We say a function $g$ is \textit{microlocalised} to $(T,\theta)$ if $g$ is essentially supported on $T$ and $\widehat{g}$ is essentially supported on $\theta$. The following theorem is the refinement of the Bourgain--Demeter--Guth decoupling theorem \cite{bdg}.
\begin{theorem}[Carbery--Li--Pang--Yung \cite{CLPY}]
\label{thm: can ref dec}
Let $\Gamma$ be a $C^{4}$ non-degenerate curve in $\R^3$. Suppose that $F=\sum_TF_T$ where each $F_T$ is microlocalised to $(T,\theta(T))$.  Suppose $Y_M\subseteq B_R$ is a union of essentially disjoint $R^{1/3}$-cubes with the property
\[
  \#\{T: Q\subseteq R^\varepsilon T\}\le M,\quad\text{for all cubes}\quad Q\subseteq Y_M.
\]
For all $2\leq p\leq 12$, we have 
\[
 \|F\|_{L^p(Y_M)}
  \lesssim_{\varepsilon}
  R^\varepsilon M^{\frac12-\frac1p}
  \Bigl(\sum_{T}
    \|F_T\|_{L^p(w_{B_R})}^p\Bigr)^{1/p}
,\]
where $w_{B_R}$ is a weight function rapidly decaying away from the ball $B_R$.
\end{theorem}
In order to obtain Theorem \ref{thm: CLPY} from this, one observes that $F:=(Ef)\cdot\psi_{B_R}$ has Fourier support in $\N_{R^{-1}}(\Gamma)$. Covering the neighbourhood by canonical boxes $\theta$ and performing the subsequent wavepacket decomposition of $F$ into functions $F_T$ microlocalised to $(T,\theta(T))$ allows the application of Theorem \ref{thm: can ref dec}. However, the canonical caps are much wider than the Fourier support of $F$, whose intersection with each cap $\theta$ only occupies a small portion of $\theta$. It seems more natural to instead use smaller caps $\gamma$ of size $R^{-1/2}\times R^{-1}\times R^{-1}$, which form a much tighter cover of $\N_{R^{-1}}(\Gamma)$. The dual objects to $\gamma$ are $R\times R\times R^{1/2}$ slabs with normal direction along $\Gamma'$, which more closely resemble the hyperplanes appearing in the supremum in \eqref{eqn: main MT}. 

Henceforth, let $\Gamma$ denote the cubic moment curve and $\gamma$ denote its small caps of size $R^{-1/2}\times R^{-1}\times R^{-1}$. The sharp decoupling theorem for caps of these sizes is due to Jung \cite{Jung}. The theorem was later extended to small caps of general sizes in \cite{gm2,mo}. 
\begin{theorem}
    [Jung \cite{Jung}]
    \label{thm: gm2}
    Let $F=\sum_{\gamma}F_\gamma$ where $\supp{\widehat{F}_\gamma}\subseteq\gamma$. Then,
    \begin{equation}
        \label{eqn: gm}
        \|F\|_{L^{10}(B_R)}\lesssim_\eps R^{1/5+\eps}\bigg(\sum_\gamma\|F_\gamma\|_{L^{10}(w_{B_R})}^{10}\bigg)^{1/10},
    \end{equation}
    where $w_{B_R}$ is a weight function rapidly decaying away from the ball $B_R$.
\end{theorem}
The key ingredient in our main theorem is to prove a weighted refinement of this result. Writing a cap as $\gamma=c_\gamma+\mathcal{L}_\gamma V$, we set $\gamma^*:=\mathcal{L}_\gamma^{-T}V$. A dual slab of $\gamma$ is any slab $S$ belonging to a fixed family of essentially disjoint lattice translates of $\gamma^*$. Thus, a dual slab $S$ of $\gamma$ has size roughly $R\times R\times R^{1/2}$, and we denote $\gamma=\gamma(S)$. We say that \(g\) is microlocalised to \((S,\gamma)\) if \(\operatorname{supp}\widehat g\subseteq C\gamma\) for a fixed \(C\geq 1\) and \(g\) decays rapidly away from \(S\) in the following sense
\[
|g(x)|\lesssim_N \|g\|_\infty
\bigl(1+|\mathcal L_\gamma^{T}(x-c_S)|\bigr)^{-N},
\qquad x\in\mathbb R^3,\quad N\geq 1.
\]
\begin{theorem}
    \label{thm: wtd ref dec}
    Let $F=\sum_SF_S$ where each $F_S$ is microlocalised to $(S,\gamma(S))$. Suppose $Y_M\subseteq B_R$ is a union of essentially disjoint $R^{1/2}$-cubes with the property 
    $$\#\{S:Q\subseteq R^\eps S\}\sim M,\quad\text{for all cubes}\quad Q\subseteq Y_M.$$
    Let $w\geq 0$ be any weight function. Then 
    \begin{equation}
        \label{eqn: main}
        \int_{Y_M}|F|^{10}w\lesssim_\eps R^\eps M^4\Bigl(\sup_{H\perp\Gamma}\int_Hw\Bigr)\sum_{S}\|F_S\|_{L^{10}}^{10}.
    \end{equation}
\end{theorem}
\begin{remark}
    Noting that the total number of small caps is $R^{1/2}$, and observing the exponent in \eqref{eqn: gm} is $(R^{1/2})^{2/5}$, one may be tempted to think the following (unweighted) refined estimate to be true:
    $$\|F\|_{L^{10}(Y_M)}\lesssim_\eps R^\eps M^{2/5}\Bigl(\sum_S\|F_S\|_{L^{10}}^{10}\Bigr)^{1/10}.$$
    However, this is false in general due to strong constructive interference between neighbouring small caps.  Using the high/low argument one can establish the weaker bound
    $$\|F\|_{L^{10}(Y_M)}\lesssim_\eps  R^{1/20+\eps}M^{3/10}\Bigl(\sum_S\|F_S\|_{L^{10}}^{10}\Bigr)^{1/10},$$ and using  refined decoupling for the parabola on each horizontal slice, one gets the bound 
      $$\|F\|_{L^{10}(Y_M)}\lesssim_\eps  R^{\eps}M^{3/5}\Bigl(\sum_S\|F_S\|_{L^{10}}^{10}\Bigr)^{1/10}.$$
    Taking $M$ consecutive caps $\gamma$ and $\widehat{F}_\gamma$ to be a smooth bump function on $\gamma$ shows that the decoupling constants above are sharp, up to the $\eps$-power. For $M\leq R^{1/6}$ we get the power $M^{3/5}$, and for $R^{1/6}\leq M\leq R^{1/2}$ we get $R^{1/20}M^{3/10}$. Note that the above estimates are stronger than simply taking $w=\mathbf{1}_{B_R}$ in \eqref{eqn: main}.
\end{remark}
Once we have established Theorem \ref{thm: wtd ref dec}, the proof of Theorem \ref{thm: main} follows immediately. We use wavepacket decomposition for the extension operator $E$ of the cubic moment curve for the small caps $\gamma$. See \S\ref{sec: wavepackets} for the details.
\begin{proof}
    [Proof of Theorem \ref{thm: main} using Theorem \ref{thm: wtd ref dec}]
We argue as in \cite{ciw}. First, we discard negligible packets, and then pigeonhole in $\|f_S\|_{L^2}$. We define $\mathbb{S}$ and $Y_M$ in terms of these pigeonholed packets. By translation-invariance we may take $B_R=B(0,R)$. By H\"older's inequality,
\begin{equation}
    \label{eqn: Holder}
    \int_{B_R}|Ef|^2w\lessapprox\Bigl(\int_{Y_M}|Ef|^{10}w\Bigr)^{1/5}\Bigl(\int_{Y_M} w\Bigr)^{4/5},
\end{equation}
for some dyadic $1\le M\lesssim R^{1/2+\eps}$, since the $R^\eps$-dilated slabs from each cap have overlap $O(R^\eps)$ in the decomposition of \S\ref{sec: wavepackets}. 
  Write $x'=(x_2,x_3)$ and choose $\chi\in\mathcal S(\mathbb R^2)$ such that $|\chi|\gtrsim 1$ on the unit disc and $\widehat\chi$ is supported in the unit disc. Set $F_S(x)=\chi(x'/R)Ef_S(x)$. The cut-off localises the two long directions of $S$ and enlarges the Fourier support by at most $R^{-1}$, so $F_S$ is microlocalised to $(S,\gamma(S))$. Theorem~\ref{thm: wtd ref dec} gives
\begin{equation}
    \label{eqn: Step A}
    \int_{Y_M}|Ef|^{10}w
    \lesssim_\eps R^\eps M^4
    \Bigl(\sup_{H\perp\Gamma}\int_Hw\Bigr)
    \sum_{S\in\mathbb S}\|F_S\|_{L^{10}(\mathbb R^3)}^{10}.
\end{equation}
For each fixed $x'$, Plancherel in $x_1$ gives
$$\int_{\mathbb R}|Ef_S(x_1,x')|^2\,\mathrm{d}x_1=\|f_S\|_{L^2}^2,\quad\text{and so}\quad \|F_S\|_{L^2}=R\|\chi\|_{L^2}\|f_S\|_{L^2}.$$
Since $f_S$ is supported on an interval of length $O(R^{-1/2})$,
Cauchy--Schwarz gives $\|F_S\|_{L^\infty}\lesssim R^{-1/4}\|f_S\|_{L^2}$. Hence
\[
    \|F_S\|_{L^{10}}^{10}
    \leq \|F_S\|_{L^2}^2\|F_S\|_{L^\infty}^8
    \lesssim \|f_S\|_{L^2}^{10}.
\]
As the norms $\|f_S\|_{L^2}$ are comparable on $\mathbb S$, we obtain
\begin{equation}
    \label{eqn: step B}
    \sum_{S\in\mathbb S}\|F_S\|_{L^{10}(\mathbb R^3)}^{10}
    \lesssim |\mathbb S|^{-4}
    \Bigl(\sum_{S\in\mathbb S}\|f_S\|_{L^2}^2\Bigr)^5
    \lesssim |\mathbb S|^{-4}\|f\|_{L^2}^{10}.
\end{equation}
For the second integral in \eqref{eqn: Holder}, we argue as follows:
$$M\int_{Y_M}w=\sum_{Q\subseteq Y_M}M\int_{Q}w\sim\sum_{Q\subseteq Y_M}\sum_{S:Q\subseteq R^\eps S}\int_Q w\lesssim\sum_{S}\int_{B_R\cap R^\eps S}w.$$
Covering $B_R\cap R^\eps S$ by $O(R^{1/2+\eps})$ slabs of size $R\times R\times 1$, we get 
$$\int_{B_R\cap R^\eps S} w\lesssim R^{1/2+\eps}\Bigl(\sup_H\int_Hw\Bigr).$$
Thus, the conclusion here is that
\begin{equation}
    \label{eqn: step C}
    M^{4}\Bigl(\int_{Y_M}w\Bigr)^{4}\lesssim|\mathbb{S}|^{4} R^{2+4\eps}\Bigl(\sup_H\int_Hw\Bigr)^{4}.
\end{equation}
Combining \eqref{eqn: Holder}, \eqref{eqn: Step A}, \eqref{eqn: step B}, and \eqref{eqn: step C} gives the power $(2+4\eps+\eps)/5=2/5+\eps$, up to logarithmic factors. Running this argument with $\eps/2$ absorbs those factors into the stated bound.
\end{proof}
The main content of the paper is the proof of Theorem \ref{thm: wtd ref dec}. To prove Theorem 1.7, we adapt the high/low argument of Guth and Maldague \cite{gm2} to caps of length \(R^{-1/2}\). The main distinction is that we use the following crude weighted estimate as the initial input to the argument instead of the trilinear extension estimate used by Guth and Maldague. 
\begin{restatable}{lemma}{crude}
    \label{lemma: crude est}
    For all weights $w\geq 0$ and $R$-ball $B_R$, we have 
    \begin{equation}
        \label{eqn: crude est}
        \int_{B_R}|Ef|^4w\lesssim_\eps R^\eps \Bigl(\sup_H\int_Hw\Bigr)\|f\|_{L^2}^4.
    \end{equation}
\end{restatable}
By pigeonholing and applying H\"older's inequality, the estimate above implies
$$\int_{B_R}|Ef|^2w\lesssim_\eps R^\eps \Bigl(\int_{B_R}w\Bigr)^{1/2}\Bigl(\sup_H\int_Hw\Bigr)^{1/2}\|f\|_{L^2}^2.$$
Covering $B_R$ by $O(R)$ unit-width slabs, we get $$\int_{B_R}w\lesssim R\Bigl(\sup_H\int_H w\Bigr).$$ Thus, Lemma \ref{lemma: crude est} already gives a Mizohata--Takeuchi estimate with exponent $1/2$:
$$\int_{B_R}|Ef|^2w\lesssim_\eps R^{1/2+\eps}\Bigl(\sup_H\int_Hw\Bigr)\|f\|_{L^2}^2.$$ Putting \eqref{eqn: crude est} through the high/low argument allows us to upgrade the exponent $1/2$ to $2/5$.
\subsection*{Acknowledgements} Part of this work was carried out at Institut Mittag-Leffler in Djursholm,
Sweden, with support from the Swedish Research Council (grant no.~2021-06594).
I thank the organisers of the autumn 2026 programme \textit{Interactions
between fractal geometry, harmonic analysis, and dynamical systems} for
hosting me. I am also grateful to Amy Tierney, whose talk during the
programme provided much of the motivation for this work.
\subsection*{AI Declaration} We have used the help of ChatGPT-6 for proofreading of the manuscript. ChatGPT-6 has also helped us better understand parts of the argument in \cite{gm2}, which led to a more simplified argument in this paper.
\section{Preliminaries}
\subsection{Scales and caps}\label{sec:scales-caps}

Fix \(R\geq 2\) and \(\varepsilon>0\) of the form $\eps=1/(10m)$ for $m\in\mathbb{N}$. In Sections 2--5, $\eps$ denotes the mesh parameter. Given the exponent $\eps_0>0$ in Theorem \ref{thm: wtd ref dec}, choose $m$ so that $16\eps\leq\eps_0$. We use the scales
$$R^{2/5}=r_0<r_1<\dots<r_{m-1}<r_m=R^{1/2},$$
where
\(
  r_k=R^{2/5+k\eps}\) for $0\leq k\leq m$. At scale \(r_k\), partition \([0,1]\) into dyadic intervals of length $r_k^{-1}$. For each such interval \(I\), let \(t_I\) be its centre. The cap
\(\gamma_k=\gamma_k(I)\) is the box 
centred at $\Gamma(t_I)$ of side-lengths $r_k^{-1},\,r_k^{-2},\,R^{-1}$ in the directions $\Gamma'(t_I),\,\Gamma''(t_I),$ and $\Gamma'''(t_I)$, respectively. Since \(r_k^{-3}\leq R^{-1}\leq r_k^{-2}\), Taylor's
formula shows that a fixed dilate of \(\gamma_k\) contains the
\(R^{-1}\)-neighbourhood of \(\Gamma(I)\). We write \(I_{\gamma_k}=I\)
and \(t_{\gamma_k}=t_I\). The notation \(\gamma_{k+1}\subset\gamma_k\)
means that the corresponding parameter intervals are nested. There are
\(\sim R^{2/5}\) caps at the coarsest scale, and each cap at a scale
\(k<m\) has \(O(R^\eps)\) children.

Let $c_{\gk}=\Gamma(t_{\gk})$. We write $\gamma_k=c_{\gk}+\mathcal{L}_{\gk} V$, and set $\gamma_k^*:=\mathcal{L}_{\gk}^{-T}V$. A dual slab of $\gamma_k$ is any slab $S$ belonging to a fixed family of essentially disjoint lattice translates of $\gamma_k^*$. Thus, a dual slab $S$ of $\gamma_k$ has size roughly $R\times r_k^2\times r_k$ with normal \(\Gamma'(t_{\gamma_k})\), and we denote $\gamma_k=\gamma_k(S)$.
\subsection{Wave packet decomposition}
\label{sec: wavepackets}
The wavepacket decomposition for our small caps of the moment curve is completely analogous to the usual wavepacket decomposition for the paraboloid (see \cite{ciw} for instance).

Let $f:\R\to\mathbb{C}$ be supported in $[0,1]$ and belong to a suitable class of functions. By translating, we may take $B_R=B(0,R)$. For each small cap $\gamma$ of the curve
$\Gamma(t)=(t,t^2,t^3)$, let $I_\gamma$ be its parameter interval,
of length $\sim R^{-1/2}$ and centre $t_\gamma$. Let $\{\psi_\gamma\}_\g$ be a smooth partition of unity adapted to the covering of $[0,1]$ by $\{I_\gamma\}_\g$. Thus,
$$f=\sum_\g f_\g,\quad\text{where}\quad f_\g:=f\psi_\g.$$ By performing a Fourier series decomposition of each $f_\g$, we get
\[
  f=\sum_{\gamma,v} f_{\gamma,v},
  \qquad
  f_{\gamma,v}(t)=R^{1/2}\tilde\psi_\gamma(t)\check{f}_\gamma(v)e^{-2\pi i vt},
\]
where $\tilde\psi_\gamma$ is a smooth bump function equal to $1$ on $\supp{\psi_\g}$, and $v$ ranges over a lattice of spacing $\sim R^{1/2}$. By Plancherel,
$\sum_{\gamma,v}\|f_{\gamma,v}\|_2^2\lesssim\|f\|_2^2$. To $(\gamma,v)$ associate the dual $R^{1/2}\times R\times R$ slab
\[
  S_{\gamma,v}
  =\bigl\{x\in\mathbb R^3:\ |x_2|,|x_3|\le R,\quad
       |x\cdot\Gamma'(t_\gamma)-v|\le R^{1/2}\bigr\}.
\]
Write $\mathbb S_\gamma=\{S_{\gamma,v}\}_v$ and $f_S=f_{\gamma,v}$
for $S=S_{\gamma,v}$. Integration by parts in
the rescaled parameter gives, for $x\in B_R$ and every $N\ge 1$,
\begin{equation}
    \label{eqn: wavepacket rapid decay}
     |Ef_S(x)|\lesssim_N R^{-1/4}\|f_S\|_2
  \bigl(1+R^{-1/2}|x\cdot\Gamma'(t_\gamma)-v|\bigr)^{-N}.\footnote{Strictly speaking, for caps meeting $0$ or $1$, the associated packets $f_S$ may have support slightly outside $[0,1]$. In such cases, we define $Ef_S$ by integrating over $\supp{f_S}$ instead of restricting to $[0,1]$.}
\end{equation}
Thus, for fixed $\eta>0$, the decomposition on $B_R$ takes the form
\[
  Ef(x)=\sum_\gamma
  \sum_{\substack{S\in\mathbb S_\gamma\\ R^\eta S\cap B_R\ne\varnothing}}
  Ef_S(x)+O_{N,\eta}(R^{-N})\|f\|_2 .
\]
\subsection{Weight functions}

Let $B=B(0,1)\subset\mathbb R^3$. Choose $\eta\in\mathcal S(\mathbb R^3)$
such that $\widehat\eta$ is radial and nonincreasing, equals $1$ on $B$,
and vanishes outside $2B$. For each scale $r_k$, define
\[
 \widehat{\eta_k}(\xi):=\widehat\eta(r_k\xi).
\]
Thus $\widehat{\eta_k}$ equals $1$ on $B(0,r_k^{-1})$ and vanishes
outside $B(0,2r_k^{-1})$. 

Choose $\rho\in\mathcal S(\mathbb R^3)$ such that
$\widehat\rho$ is even, equals $1$ on $V$, and vanishes outside $2V$.
For each cap $\gamma_k$, define
\[
 \widehat{\rho}_{\gamma_k}(\xi)
 :=\widehat\rho\bigl(D^{-1}\mathcal{L}_{\gk}^{-1}(\xi-c_{\gk})\bigr),
\]
where $D=D_\varepsilon\geq1$ is fixed. Thus
$\widehat{\rho}_{\gamma_k}$ equals $1$ on $D\gamma_k$ and vanishes
outside $2D\gamma_k$, with dilations taken about the centre of the cap.

Set $\delta=\eps^{10}$. Writing $\gamma_k^*$ for the dual box centred at the origin, set
\[
 w_{\gamma_k}(x):=\sup_{y\in x+R^\delta\gamma_k^*}|\rho_{\gamma_k}(y)|.
\]
At the coarsest scale put $\omega_{\gamma_0}:=w_{\gamma_0}$.
For each child $\gamma_{k+1}\subset\gamma_k$, define the pointwise maximum
\[
 \omega_{\gamma_{k+1}}
 :=\max\Bigl\{
     w_{\gamma_{k+1}},|\eta_{k+1}|,\,
     \omega_{\gamma_k}*|\rho_{\gamma_{k+1}}|*|\eta_{k+1}|
   \Bigr\}.
\]
\begin{lemma}\label{lemma: omega L^1 norm}
For every \(0\le k\le m\) and every cap \(\gamma_k\), we have
$$\|\rho_{\gk}\|_{L^1(\R^3)}\lesssim 1\quad\text{and}\quad\|\omega_{\gamma_k}\|_{L^1(\mathbb R^3)}\lesssim_\varepsilon R^{3\delta}.$$
\end{lemma}

\begin{proof}
By rescaling,
\(\|\rho_{\gamma_k}\|_1=\|\rho\|_1\). Similarly, we also have
\(\|\eta_k\|_1=\|\eta\|_1\). Write $\gamma_k=c_{\gk}+\mathcal{L}_{\gk}V$. Since
\(|\mathcal{L}_{\gk}^T(y-x)|\lesssim R^\delta\) whenever
\(y\in x+R^\delta\gamma_k^*\), the rapid decay of \(\rho\) therefore gives
\[
  w_{\gamma_k}(x)
  \lesssim_\varepsilon |\gamma_k^*|^{-1}
  (1+R^{-\delta}|\mathcal{L}_{\gk}^Tx|)^{-4}.
\]
Integrating in \(x\) gives
\(\|w_{\gamma_k}\|_1\lesssim_\varepsilon R^{3\delta}\).

For \(k\ge1\), bounding the maximum by the sum and applying Young's
inequality gives
\[
  \|\omega_{\gamma_k}\|_1
  \le \|w_{\gamma_k}\|_1+\|\eta\|_1
     +\|\rho\|_1\|\eta\|_1\,\|\omega_{\gamma_{k-1}}\|_1.
\]
Since \(\omega_{\gamma_0}=w_{\gamma_0}\) and there are only
\(m=O_\varepsilon(1)\) scales, iteration gives
\(\|\omega_{\gamma_k}\|_1\lesssim_\varepsilon R^{3\delta}\),
as claimed.
\end{proof}
We have the following local constancy property involving the above weights.
\begin{lemma}\label{lemma: local constancy 1}
    Let $\gamma_k$ be a small cap, and let $G_{\gk}$ be a function Fourier supported on the dilate $D\gk$. Then
    $$|G_{\gamma_k}|^2\lesssim |G_{\gamma_k}|^2*|\rho_{\gk}|,\quad|G_{\gamma_k}|^2\lesssim |G_{\gamma_k}|^2*\omega_{\gk}.$$
\end{lemma}
\begin{proof}
    By the Fourier supports of $G_{\gk}$ and $\rho_{\gk}$, it is clear that 
    $$G_{\gk}=G_{\gk}*\rho_{\gk}.$$ By Cauchy--Schwarz,
    $$|G_{\gk}|^2\leq \|\rho_{\gk}\|_{L^1}|G_{\gk}|^2*|\rho_{\gk}|.$$ Since $\|\rho_{\gk}\|_{L^1}\lesssim 1$, and $|\rho_{\gk}|\leq w_{\gk}\leq\omega_{\gk}$, the two bounds follow from the above.
\end{proof}
We also need the following property, which is straightforward to verify.
\begin{lemma}
    \label{lemma: omega rapid decay}
    For all $\gamma_k$, and $\lambda\geq 1$, we have
    $$\int_{\R^3\setminus \lambda R^\delta\gamma_k^*}\omega_{\g_k}\lesssim_{\eps,N} R^{3\delta}\lambda^{-N}\all N\geq 1.$$
\end{lemma}
The pointwise decay of $w_{\gk}$ follows as in the proof of
Lemma~3.13 of \cite{roy}. The asserted bound then follows
by the induction argument in the proof of Lemma~3.12 of \cite{roy},
using Young's inequality. 
\section{The $TT^*$ estimate}
In this section we prove Lemma \ref{lemma: crude est}. Let us recall the statement.
\crude*
We first prove the corresponding bilinear estimate with a slightly sharper factor, which we define now. For the weight $w\geq 0$, define 
$$C_{\mathrm{KT}}(w):=\sup\big\{\rho^{-1}w(B_\rho):B_\rho\text{ is a $\rho$-ball, } 1\leq\rho\leq R\big\}.$$ 
This generalises the notion of $1$-Katz--Tao constant for sets to weights.
\begin{lemma}
    For all $K^{-1}$-intervals $I,J$ with $\dist(I,J)\geq K^{-1}$, we have
    $$\int_{B_R}|Ef_IEf_J|^2w\lesssim_K (\log R)\, C_{\mathrm{KT}}(w)\|f\|_{L^2(I)}^2\|f\|_{L^2(J)}^2.$$
\end{lemma}
\begin{proof}
   Define the operator $$TF(x):=\int e^{2\pi ix\cdot(\Gamma(s)+\Gamma(t))}F(s,t)\psi_I(s)\psi_J(t)\dd{s}\,\dd{t},$$ for some smooth cut-off functions $\psi_I$ and $\psi_J$, both equal to $1$ on their respective intervals. This recovers $Ef_IEf_J$ when $F(s,t)=f_I(s)f_J(t)$. It is straightforward to check that 
    $$TT^* g(x)=\int K(x-y)g(y)w(y)\dd{y},$$ where the $TT^*$ kernel $K$ is given by 
    $$K(x)=\int e^{2\pi ix\cdot(\Gamma(s)+\Gamma(t))}|\psi_I(s)|^2|\psi_J(t)|^2\dd{s}\dd{t}.$$
    Now we apply the change of variables 
   $$u=s+t,\;v=s^2+t^2.$$ It follows that $s^3+t^3=(3uv-u^3)/2=:\Phi(u,v)$. The Jacobian of the transformation is $\frac{\partial(s,t)}{\partial(u,v)}=\frac{1}{2(t-s)}$. Thus,
   $$K(x)=\int e^{2\pi i x\cdot\big(u,v,\Phi(u,v)\big)}\frac{|\psi_I(s(u,v))|^2|\psi_J(t(u,v))|^2}{2|t(u,v)-s(u,v)|}\dd{u}\dd{v}.$$ Due to the separation between the arcs, the denominator is bounded below by $K^{-1}$. Now $(u,v,\Phi(u,v))$ determines a surface of non-vanishing Gaussian curvature. By standard stationary phase method (see \cite[Chapter VIII, §3.1, Theorem 1]{stein_book}), it follows that 
   \begin{equation}
       \label{eqn: kernel decay}
       |K(x)|\lesssim (1+|x|)^{-1}\all x\in\R^3.
   \end{equation}
   Now, 
   $$|TT^* g(x)|^2\leq\Bigl(\int_{B_R}|K(x-y)|w(y)\dd{y}\Bigr)\Bigl(\int_{B_R}|K(x-y)||g(y)|^2w(y)\dd{y}\Bigr),$$ from which it follows that 
   $$\|T\|=\|TT^*\|^{1/2}\leq \Bigl(\sup_{x\in B_R}\int_{B_R}|K(x-y)|w(y)\dd{y}\Bigr)^{1/2}.$$
   For $x\in B_R$ fixed, we split the integral into dyadic annuli $A(x,\rho):=B(x,\rho)\setminus B(x,\rho/2)$, and use the kernel estimate \eqref{eqn: kernel decay}:
   \begin{align*}
       \int_{B_R}|K(x-y)|w(y)\dd{y}&\lesssim \int_{B(x,1)}|K(x-y)|w(y)\dd{y}+\sum_{2\leq \rho\leq R}\int_{A(x,\rho)}|K(x-y)|w(y)\dd{y}\\&\lesssim w(B(x,1))+\sum_{2\leq\rho\leq R}\rho^{-1}w(B(x,\rho))\lesssim (\log R)\, C_{\mathrm{KT}}(w),
   \end{align*}
    and the conclusion follows.
\end{proof}
Next we apply a broad/narrow argument to convert the bilinear estimate into a linear one. 
\begin{lemma}
   We have
    $$\int_{B_R}|Ef|^4w\lesssim(\log R) H(w)\|f\|_{L^2}^4.$$
\end{lemma}
\begin{proof}
Fix a large $K$, and partition $[0,1]$
into intervals of length $K^{-1}$. Write $I\nsim J$ when
$\operatorname{dist}(I,J)\ge K^{-1}$. For such pairs the bilinear
estimate gives
\[
  \int_{B_R} |Ef_I\,Ef_J|^2w
  \lesssim_{\varepsilon,K} (\log R) H(w)
  \|f_I\|_2^2\|f_J\|_2^2 .
\]
At each $x$, choose $I_0$ maximising $|Ef_I(x)|$. The contribution
of $I_0$ and its two neighbours is at most $3|Ef_{I_0}(x)|$.
For every remaining $J$ we have
$|Ef_J(x)|\le |Ef_{I_0}(x)Ef_J(x)|^{1/2}$. Hence, we have the broad/narrow inequality
\[
  |Ef|\le 3\max_I |Ef_I|
       +K\max_{I\nsim J}|Ef_I\,Ef_J|^{1/2}.
\]
Taking fourth powers, integrating, and summing the bilinear estimate
over separated pairs gives
\[
  \int_{B_R} |Ef|^4w
  \le C\sum_I\int_{B_R} |Ef_I|^4w
     +C_{\varepsilon,K}(\log R) H(w)\|f\|_2^4 ,
\]
where the constant $C$ in the narrow term is independent of $K$. Let $A(R)$ be the least constant such that
$\int_{\tilde B_R} |Eg|^4\tilde w\le A(R)H(\tilde w)\|g\|_2^4$ for every non-negative weight $\tilde w$ and $R$-ball $\tilde B_R$. This is finite since
$\|Eg\|_\infty\le\|g\|_2$ and $|\tilde w(B_R)|\lesssim RH(\tilde w)$. For $I=[a,a+K^{-1}]$, put $g_I(u)=K^{-1/2}f(a+K^{-1} u)$ and
\[
  L_I x=\bigl(K^{-1}(x_1+2ax_2+3a^2x_3),\,
              K^{-2}(x_2+3ax_3),\,K^{-3}x_3\bigr).
\]
Then $\|g_I\|_2=\|f_I\|_2$ and
$|Ef_I(x)|=K^{-1/2}|Eg_I(L_Ix)|$. Since $\det L_I=K^{-6}$,
\[
  \int_{B_R} |Ef_I(x)|^4w(x)\,dx
  =K^{4}\int_{L_I(B_R)}|Eg_I(y)|^4\tilde w(y)\,dy,
\]
where $\tilde w:=w\circ L_I^{-1}$. Since $|\det L_I|=K^{-6}$ and
$(L_Ix)\cdot\Gamma'(u)=K^{-1}x\cdot\Gamma'(a+K^{-1}u)$, we have
\[
\begin{aligned}
\int_{\{y:\,|y\cdot\Gamma'(u)-b|\le 1\}} \widetilde w(y)\,dy
&= K^{-6}
   \int_{\{x:\,|x\cdot\Gamma'(a+K^{-1}u)-Kb|\le K\}} w(x)\,dx \\
&\le K^{-5} H(w).
\end{aligned}
\]
For the last inequality, take $K$ to be an integer and cover
$[Kb-K,Kb+K]$ by $K$ intervals of length $2$. Each corresponding
slab has $w$-mass at most $H(w)$, since $a+K^{-1}u\in I$.
Taking the supremum over $u\in[0,1]$ and $b\in\mathbb R$ gives
$H(\widetilde w)\le K^{-5}H(w)$. Note that $L_I(B_R)$ is contained in a ball of radius $O(R/K)$. Consequently,
\[
  \int_{B_R} |Ef_I|^4w
  \le K^4A(O(R/K))H(\tilde w)\|g_I\|_2^4
  \le K^{-1} A(O(R/K))H(w)\|f_I\|_2^4 .
\]
Summing in $I$ and using $\sum_I\|f_I\|_2^4\le\|f\|_2^4$ yields
\[
  A(R)\le C_{\varepsilon,K}(\log R)+\frac{C}{K}A(O(R/K)).
\]
Now we choose $K$ sufficiently large so that $A(O(R/K))\leq A(R)$ and $C/K\le 1/2$. This proves the claim.
\end{proof}
For our purposes, we need a version of Lemma \ref{lemma: crude est} which applies to arbitrary functions with Fourier support in $\N_{R^{-1}}(\Gamma)$. Applying the extension formulation to each slice provides this.
\begin{lemma}
    \label{lemma: crude nbhd ver}
    Let $F$ be a Schwartz function with Fourier transform supported in an $O(R^{-1})$ neighbourhood of $\Gamma$. For every weight $w\geq 0$ and every $R$-ball $B_R$, we have
    $$\int_{B_R}|F|^4w\lesssim (\log R)R^{-4}H(w)\|F\|_{L^2}^4.$$
\end{lemma}
    \begin{proof}
We may assume that \(\widehat F\) is supported in \(0\leq \xi_1\leq 1\). Indeed, the remaining part has Fourier support in two balls of radius \(O(R^{-1})\), so its \(L^\infty\) norm is \(\lesssim R^{-3/2}\|F\|_2\). Since \(w(B_R)\lesssim R H(w)\), its contribution to the estimate is \(\lesssim R^{-5}H(w)\|F\|_2^4\).

Set $f_v(t):=\widehat F(t,t^2+v_1,t^3+v_2)$ for $v\in\mathbb R^2$.
The support hypothesis gives $|v|\lesssim R^{-1}$, so Fourier inversion
yields, with $x'=(x_2,x_3)$,
\[
  F(x)=\int_{|v|\lesssim R^{-1}} e^{2\pi i x'\cdot v}Ef_v(x)\,dv .
\]
By Minkowski's inequality, the linear weighted estimate for $E$, and
Cauchy--Schwarz in $v$,
\[
  \|F\|_{L^4(B_R,w)}
  \lesssim [(\log R)H(w)]^{1/4}
  \int_{|v|\lesssim R^{-1}}\|f_v\|_2\,dv
  \lesssim [(\log R)H(w)]^{1/4}R^{-1}\|F\|_2 .
\]
Here $\int_{\mathbb R^2}\|f_v\|_2^2\,dv=\|F\|_2^2$ by Plancherel.
Taking fourth powers proves the claim.
\end{proof}
\section{Setup for the high/low argument}
In this section we lay the groundwork for the high/low algorithm, which has been used extensively in decoupling theory. It was used to prove small cap decoupling for the cubic moment curve \cite{gm2,mo} and recently for moment curves in higher dimensions \cite{jo}, following earlier work of Demeter, Guth and Wang \cite{dgw}. Other
instances include small cap decoupling for the cone \cite{gm}, canonical decoupling for the parabola\footnote{with an improved polylogarithmic constant.} \cite{gmw}, small cap decoupling for the parabola \cite{fgm}, and decoupling for general convex planar curves\footnote{with no additional regularity assumptions like $C^1$ or even differentiability.} \cite{roy}. The algorithm used here is closest to the one used in \cite{gm2}, with some differences: 

The main modification is the use of our weighted $L^4$ estimate \eqref{eqn: crude est} as the initial input to the high/low argument instead of the trilinear extension estimate used in \cite{gm2}. The specific form of \eqref{eqn: crude est} allows several simplifications to the argument. Since it is a linear estimate, we can avoid a broad/narrow analysis in the high/low argument itself. The $L^2$ norm on its right-hand side then allows us to pass to the square function by local $L^2$-orthogonality. In the high-dominated case, we apply cone decoupling at the fixed exponent $4$ (instead of the scale-dependent exponents from \cite{gm2}), which leads to an $\ell^8 L^8$ sum over the caps. On the level $|F|\sim\alpha$, estimating six of the eight factors in $L^\infty$ (thanks to the pruning in \S\ref{sec: pruning}) contributes a factor of $(\beta/\alpha)^6$, where
$\beta$ is the size of the finest-scale square function. Moving $\alpha^{-6}$ to the left turns the $\alpha^4$ from the $L^4$ weighted input into the desired $\alpha^{10}$ needed for the $L^{10}$ estimate. We can unwind the remaining $\ell^2 L^2$
sum over coarse caps by $L^2$-orthogonality across the finer caps, avoiding the cylindrical decoupling step used in \cite{gm2}. Finally, we can treat the low case already at $r_0=R^{2/5}$, so a single pruning procedure suffices.
\subsection{Reduction to a level-set estimate}
First, we reduce Theorem \ref{thm: wtd ref dec} to a level-set estimate. Define the finest scale square function $g_m$ as $g_m=\sum_\gamma|F_\gamma|^2*\omega_\g.$ For dyadic \(\alpha,\beta>0\), define
\[
\begin{aligned}
  \U
  :=\bigl\{x\in B_R:\;&
      \alpha\le |F(x)|<2\alpha,\quad
      \beta\le g_m(x)<2\beta
  \bigr\}.
\end{aligned}
\]
Theorem \ref{thm: main} follows from the following level-set estimate.
\begin{prop}\label{prop: level-set est}
    For all dyadic $\alpha,\beta>0$ and $\U$ defined as above,
    $$\alpha^{10}|w(\U)|\lesssim_\eps R^{15\eps} H(w)\beta^4\sum_\g\|F_\g\|_{L^2}^2.$$
\end{prop}
Let us explain the implication. First, we discard packets with negligible amplitude, and pigeonhole the remaining amplitudes, so that $\|F_S\|_{L^{10}}\sim a|S|^{1/10}$ or $\|F_S\|_{L^{10}}\sim 0$ for all $S$. Then $|F|\lesssim R^{1/2}a$. On the level-set $U_{\leq a}$ where $|F|\leq a$, we have $$\int_{U_{\leq a}}|F|^{10}w\leq a^{10}w(B_R)\leq a^{10} RH(w).$$ This is clearly less than the desired right-hand side since $M\geq 1$, and $|S|\sim R^{5/2}$. Thus, it suffices to look at level-sets $$U_\alpha:=\{x\in B_R:\alpha\leq |F(x)|<2\alpha\},$$ for dyadic numbers $a\leq \alpha\lesssim R^{1/2}a$. For $x\in U_\alpha$, observe that 
\begin{equation}
    \label{eqn: alpha beta relation}
    \alpha^2\leq |F(x)|^2\leq \big(\sum_\gamma |F_\gamma(x)|\big)^2\lesssim R^{1/2}\sum_{\gamma}|F_\gamma(x)|^2\lesssim R^{1/2}g_m(x).
\end{equation}
The last line follows from Lemma \ref{lemma: local constancy 1}, using the fact that $\supp{\widehat{F}}_\gamma\subseteq C\gamma$. 

Recalling that $\gamma=c_\gamma+\mathcal{L}_\gamma V$, similar to \eqref{eqn: wavepacket rapid decay} we have 
 \begin{equation}
     \label{eqn: FS rapid decay}
     |F_S(y)|\lesssim_N a(1+|\mathcal{L}_\gamma^{T}(y-c_S)|)^{-N}\all N\geq 1,
 \end{equation}
where $c_S$ denotes the centre of the slab $S$. Define \(\mathcal A(x)=\{\gamma:x\in R^\varepsilon S\text{ for some }S\in\mathbb S_\gamma\}\). Then 
\[
g_m(x)=\sum_{\gamma\in\mathcal A(x)}
 (|F_\gamma|^2*\omega_\gamma)(x)
 +O_{\varepsilon,N}(R^{-N}a^2).
\]
Indeed, this follows from \eqref{eqn: FS rapid decay} and Lemma \ref{lemma: omega rapid decay}. By the incidence upper bound in Theorem \ref{thm: wtd ref dec}, we have $\#\mathcal{A}(x)\lesssim M$ for all $x\in Y_M$. Using Lemma \ref{lemma: omega L^1 norm}, for all such $x\in Y_M$ it follows that 
$$g_m(x)\lesssim Ma^2\|\omega_{\g}\|_{L^1}\lesssim Ma^2R^{3\delta}.$$ Thus, it suffices to look at level sets $\U$ with $a\leq\alpha\lesssim R^{1/2}a$ and $R^{-1/2}a^2\lesssim\beta\lesssim Ma^2R^{3\delta}$. The same upper bound for $\beta$ holds with $\min\{M,R^{1/2}\}$ in place of $M$, since there are $O(R^{1/2})$ caps in total. Thus there are only $O((\log R)^2)$ many dyadic choices of such pairs $(\alpha,\beta)$. We now apply the proposition with the weight $\tilde{w}:=\mathbf{1}_{Y_M}w$ on each $\U$. This gives,
$$\int_{\U\cap Y_M}|F|^{10}w\lesssim\alpha^{10}|\tilde{w}(\U)|\lesssim_\eps R^{15\eps} H(\tilde{w})\beta^4\sum_{\gamma}\|F_\gamma\|_{L^2}^2.$$
Now $H(\tilde{w})\leq H(w)$ and $\beta^4\lesssim_\eps R^{12\delta}M^4 a^8$. Finally, by the local constancy of wavepackets, 
$$a^8\sum_{\gamma}\|F_\gamma\|_{L^2}^2\lesssim a^8\sum_S\|F_S\|_{L^2}^2\lesssim a^{10}\sum_S |S|\sim\sum_S\|F_S\|_{L^{10}}^{10}.$$ 

Summing the dyadic levels costs in total at most $(\log R)^{O(1)}R^{15\eps+12\delta}\lesssim_\eps R^{16\eps}\leq R^{\eps_0}$, since $\delta=\eps^{10}$ and $\eps\leq 1/10$. This gives the power in Theorem \ref{thm: wtd ref dec}.

Let us choose $\alpha$ and $\beta$ and keep them fixed from here on. Note that the proposition follows immediately if $$\sum_\g\|F_\g\|_{L^2}^2\geq R^3\alpha^2.$$
Indeed, by \eqref{eqn: alpha beta relation}, for $x\in\U$ we have $\alpha^8\lesssim R^2\beta^4$. Using this with the above, we get 
$$\alpha^{10}w(\U)\lesssim \alpha^{10} RH(w)\lesssim \beta^4 H(w)\sum_\g\|F_\g\|_{L^2}^2,$$ which proves the proposition. Thus, for the remainder of the argument, we shall assume that
\begin{equation}
    \label{eqn: energy bound}
    \sum_\g\|F_\g\|_{L^2}^2\leq R^3\alpha^2
\end{equation}
holds for the chosen $\alpha$.
\subsection{A pruning process for wavepackets}\label{sec: pruning}
For each cap \(\gamma_k\), let \(\mathbb T_{\gamma_k}\) be the tiling by
translates of its \(r_k\times r_k^2\times R\) dual box. We use the associated
non-negative partition of unity \(\{\psi_T\}_T\) with $\supp\widehat{\psi}_T\subset C(\gamma_k-\gamma_k)$ for some suitable constant $C$, and the weight \(\omega_{\gamma_k}\) adapted to this box.

Write \(F=\sum_\gamma F_\gamma\) at the finest scale.
Let \(A=A_\eps\) be a sufficiently large constant whose size will be specified later. Set
\[
  d_k:=2A^{m-k},\qquad \lambda_k:=A d_k\,\frac{\beta}{\alpha}.
\]
Starting with \(F_{\gamma_m}^{m+1}:=F_\gamma\) for \(\gamma_m=\gamma\),
prune successively for \(k=m,\ldots,1\). For each \(\gamma_k\), set
\[
  a_T:=\|\psi_T^{1/2}F_{\gamma_k}^{k+1}\|_\infty,\qquad
  \mathbb T_{\gamma_k}^{\mathrm g}
    :=\{T\in\mathbb T_{\gamma_k}:a_T\le\lambda_k\}.
\]
Retain the good packets and sum them in each parent cap by setting
\[
  F_{\gamma_k}^{k}
    :=\sum_{T\in\mathbb T_{\gamma_k}^{\mathrm g}}
          \psi_T F_{\gamma_k}^{k+1},\qquad
  F_{\gamma_{k-1}}^{k}
    :=\sum_{\gamma_k\subset\gamma_{k-1}}F_{\gamma_k}^{k}.
\]
At each scale \(0\le k\le m\), write
\[
  F^{k+1}:=\sum_{\gamma_k}F_{\gamma_k}^{k+1}.
\]
In this notation, we have $F_\gamma= F_{\gamma_m}^{m+1}$ and $F=F^{m+1}$. The pruning has been performed so that the following holds.
\begin{lemma}
    \label{lemma: pruning bound}
    For $0\leq k<m$ and all $\gamma_k$, we have $\|F^{k+1}_{\gk}\|_{L^\infty}\lesssim R^\eps \lambda_{k+1}\lesssim_\eps R^\eps\beta/\alpha$.
\end{lemma}
\begin{proof}
    We have,
    $$F^{k+1}_{\gk}= \sum_{\gamma_{k+1}\subset\gk}F^{k+1}_{\gamma_{k+1}}=\sum_{\gamma_{k+1}\subset\gk}\sum_{T\in\mathbb{T}^g_{\gamma_{k+1}}}\psi_T F^{k+2}_{\gamma_{k+1}}.$$
     Since each $\gamma_k$ contains $O(R^\eps)$ many $\gamma_{k+1}$, we have 
     $$|F^{k+1}_{\gamma_k}|\lesssim \sum_{\gamma_{k+1}\subset\gamma_k}\sum_{T\in\mathbb{T}^g_{\gamma_{k+1}}}\psi_T^{1/2}\|\psi_T^{1/2}F^{k+2}_{\gamma_{k+1}}\|_{L^\infty}\lesssim R^\eps\lambda_{k+1}\sum_{T\in\mathbb{T}_{\gamma_{k+1}}}\psi_T^{1/2},$$ where the last step used the definition of the family $\mathbb{T}^g_{\gamma_{k+1}}$. Finally, observe that $\sum_T\psi_T^{1/2}\lesssim 1$.
\end{proof}
Next, we observe that the pruning process retains the Fourier support of the functions $F_{\gk}$, up to small dilations.
\begin{lemma}
\label{lemma: pruned support}
For every scale \(k\geq 1\) and every cap \(\gamma_k\),
\[
  \supp\widehat{F}_{\gamma_k}^{k+1}
  \,\cup\, \supp\widehat{F}_{\gamma_k}^{k}
  \subset C_\varepsilon\gamma_k,
\]
for some constant $C_\eps\geq 1$.
\end{lemma}
\begin{proof}
Fix \(\gamma_k\). Pruning at a cap
\(\gamma_j\) multiplies the function by \(\sum_{T\in\mathbb T_{\gamma_j}^{\mathrm g}}\psi_T\),
whose Fourier support lies in \(C(\gamma_j-\gamma_j)\). For all $j\geq k$, this is contained in \(C'(\gamma_k-\gamma_k)\). Now $F_{\gamma_k}$ has Fourier support in a fixed dilate of $\gamma_k$, and each pruning step
adds the centred box \(C'(\gamma_k-\gamma_k)\) to this set. Since there are
at most \(m=O(\eps^{-1})\) steps in the process, the Fourier supports of $F^{k+1}_{\gamma_k}$ and $F^k_{\gk}$ lie in
\(C_\varepsilon\gamma_k\).
\end{proof}
As an immediate consequence of the observation about the Fourier support, we have almost $L^2$-orthogonality in the following sense.
\begin{lemma}
    \label{lemma: unwinding}
For all $k\geq 1$, 
$$\sum_{\gamma_k}\|F^{k+1}_{\gamma_k}\|_{L^2}^2\lesssim_\eps\sum_\gamma\|F_\gamma\|_{L^2}^2.$$
\end{lemma}
\begin{proof}
    We have $F^{k+1}_{\gk}=\sum_{\gamma_{k+1}\subset\gamma_k}F^{k+1}_{\gamma_{k+1}}$, whose summands are Fourier supported in $B_\eps\gamma_{k+1}$ by the above lemma. Since these sets are $O_\eps(1)$-overlapping, we get 
    $$\|F^{k+1}_{\gk}\|_{L^2}^2\lesssim_\eps\sum_{\gamma_{k+1}\subset\gk}\|F^{k+1}_{\gamma_{k+1}}\|_{L^2}^2\implies\sum_{\gk}\|F^{k+1}_{\gamma_k}\|_{L^2}^2\lesssim_\eps\sum_{\gamma_{k+1}}\|F^{k+1}_{\gamma_{k+1}}\|_{L^2}^2\leq\sum_{\gamma_{k+1}}\|F^{k+2}_{\gamma_{k+1}}\|_{L^2}^2,$$
    where the last step uses the relation $|F^{k+1}_{\gamma_{k+1}}|\leq|F^{k+2}_{\gamma_{k+1}}|$. Repeating the argument $m-k-1$ times yields the desired bound.
\end{proof}
\subsection{High/low decomposition} First, we define square functions at the intermediate scales. For $k\in\{1,\dots,m-1\}$, the square function at scale $k$ is defined as
\[
  g_k:=\sum_{\gamma_k}|F_{\gamma_k}^{k+1}|^2*\omega_{\gamma_k}.
\]
This matches the definition of the finest scale square function $g_m$ introduced previously.

The low and high parts of $g_k$ are defined as
$$
  g_k^{\mathrm{lo}}:=g_k*\eta_{k+1},
  \qquad
  g_k^{\mathrm{hi}}:=g_k-g_k^{\mathrm{lo}}.$$

The high parts of the square functions are controlled by Guth and Maldague's small cap decoupling theorem for the cone \cite{gm}, which we recall below. Subdivide the \(L^{-1}\)-neighbourhood of the
truncated cone
\(\mathcal{C}=\{(\xi_1,\xi_2,\xi_3):\xi_1^2+\xi_2^2=\xi_3^2,\,
\tfrac12\le\xi_3\le1\}\) into
\(L^{-\beta_2}\times L^{-\beta_1}\times L^{-1}\) small caps $\vartheta$,
where \(\beta_1\in[\tfrac12,1]\) and \(\beta_2\in[0,1]\).
Here, \(L^{-\beta_2}\) corresponds to the flat direction of the cone
and \(L^{-\beta_1}\) corresponds to the angular direction.
\begin{theorem}[Guth--Maldague \cite{gm}]
\label{thm: cone dec}
Let \(\beta_1\in[\tfrac12,1]\) and \(\beta_2\in[0,1]\).
For \(p\ge2\),
\begin{equation}\label{eqn: cone dec}
     \int_{\mathbb R^3}|F|^p
  \lesssim_\eps L^\varepsilon
  \Bigl(
    L^{(\beta_1+\beta_2)(\frac p2-1)}
    +L^{(\beta_1+\beta_2)(p-2)-1}\\
    +L^{(\beta_1+\beta_2-\frac12)(p-2)}
  \Bigr)
  \sum_\vartheta\|F_\vartheta\|_{L^p(\mathbb R^3)}^p,
\end{equation}
for any Schwartz function \(F:\mathbb R^3\to\mathbb C\) with
Fourier transform supported in \(\mathcal N_{L^{-1}}(\mathcal{C})\).
\end{theorem}
The following is the version of Guth and Maldague's second high lemma \cite[Lemma 24]{gm2} that we will be using. The modification we make is to replace their scale-dependent cone decoupling exponent \(p=2+2/\beta_1\)
by \(p=4\) at every scale.
\begin{lemma}
    [High lemma]
    \label{lemma: high lemma}
    The high parts of the square functions satisfy
    \begin{equation}
        \label{eqn: high}
        \int |g_k^{\mathrm{hi}}|^4\lesssim_\eps R^{8\eps} r_k\sum_{\gamma_k}\|F_{\gamma_k}^{k+1}\|_{L^8}^8.
    \end{equation}
\end{lemma}
\begin{proof}
Put \(L=R/r_k\) and define \(\beta_1=\log r_k/\log L\), so that
\(L^{\beta_1}=r_k\) and \(\tfrac12\le\beta_1\le1\). We follow the proof
of Guth--Maldague's second high lemma \cite[Lemma~24]{gm2}, applying Theorem \ref{thm: cone dec} at \(p=4\) at every scale in place of their
\(p=2+2/\beta_1\). For each cap put
\[
  u_{\gamma_k}=|F_{\gamma_k}^{k+1}|^2*\omega_{\gamma_k},\qquad
  h_{\gamma_k}=u_{\gamma_k}-u_{\gamma_k}*\eta_{k+1},
  \qquad g_k^{\mathrm{hi}}=\sum_{\gamma_k}h_{\gamma_k}.
\]
The Fourier support of \(h_{\gamma_k}\) lies in the high part of the
corresponding difference plank $\gk-\gk$. Apply the transformation
\cite[Proposition~20]{gm2},
\[
  \eta=T\xi
  =\left(\frac{\xi_2}{2},
         \frac{\xi_1-\xi_3/6}{\sqrt2},
         \frac{\xi_1+\xi_3/6}{\sqrt2}\right),
\]
which maps the high parts of $\gk-\gk$ to planks of the light cone at heights
\(r_{k+1}^{-1}\lesssim|\eta_3|\lesssim r_k^{-1}\). Use a smooth dyadic partition
of the height, treating the two signs of \(\eta_3\) separately.
Let \(P_s\) denote the Fourier projection to 
\(\eta_3\sim s^{-1}\). There are \(O(\log R)\) height bands, so the triangle inequality
gives one $s$ for which
\[
  \|g_k^{\mathrm{hi}}\|_4^4
  \lesssim (\log R)^4\|P_sg_k^{\mathrm{hi}}\|_4^4.
\]
Dilate this band by \(s\) in frequency. In the variables \(\zeta=s\eta\)
we have \(|\zeta_3|\sim 1\).
To track the enlargement of the cone caps in \cite[Proposition~20(2)]{gm2}, use a cone scale \(S\asymp_\eps R^{-\eps/\beta_1}L\), with the implicit factor chosen sufficiently small. On the band of height \(s^{-1}\), the dilated planks have angular width \(O_\eps(s/r_k^2)\) and normal thickness \(O_\eps(s/R)\). Since \(s\lesssim_\eps R^\eps r_k\), these fit in cone caps of dimensions \(1\times S^{-\beta_1}\times S^{-1}\). Their angular width is \(S^{-\beta_1}\asymp_\eps R^\eps/r_k\), and the plank directions are \(\asymp r_k^{-1}\)-separated. Grouping the directions at this width therefore requires at most \(J\lesssim_\eps R^{2\eps}\) families, with distinct cone caps in each family, as in the proposition. Apply Theorem \ref{thm: cone dec} to each family with \(p=4\) and \(\beta_2=0\). Since \(S\lesssim L\) and \(2\beta_1-1\ge0\), the factor in parentheses in \eqref{eqn: cone dec} satisfies
\[
  S^{\beta_1}+2S^{2\beta_1-1}
  \lesssim L^{\beta_1}+2L^{2\beta_1-1}
  =r_k+\frac{2r_k^3}{R}\le 3r_k.
\]
The remaining factor in \eqref{eqn: cone dec} is \(S^\eps\lesssim R^\eps\). Summing the families in the fourth-power estimate costs \(J^3\lesssim_\eps R^{6\eps}\) by H\"older's inequality.
Undoing \(sT\) gives the same change-of-variables factor on both
sides, so
\[
  \|P_sg_k^{\mathrm{hi}}\|_4^4
  \lesssim_\eps R^{7\eps}r_k
  \sum_{\gamma_k}\|P_sh_{\gamma_k}\|_4^4.
\]
The projections are bounded on \(L^4\), and $\|\omega_{\gamma_k}\|_{L^1}\lesssim_\eps R^{3\delta}$ by Lemma \ref{lemma: omega L^1 norm}. Young's convolution inequality gives
\[
  \|P_s h_{\gamma_k}\|_4
  \lesssim (1+\|\eta\|_1)\|\omega_{\gamma_k}\|_1
           \big\||F_{\gamma_k}^{k+1}|^2\big\|_4
  \lesssim_\eps R^{3\delta}\|F_{\gamma_k}^{k+1}\|_8^2.
\]
Taking fourth powers contributes $R^{12\delta}$. Since $(\log R)^4 R^{12\delta}\lesssim_\eps R^\eps$, we obtain
\[
  \int_{\mathbb R^3}|g_k^{\mathrm{hi}}|^4
  \lesssim_\varepsilon R^{8\varepsilon} r_k
  \sum_{\gamma_k}\|F_{\gamma_k}^{k+1}\|_{L^8(\mathbb R^3)}^8,
\]
which is the desired estimate.
\end{proof}
The low part of $g_k$ is controlled pointwise by $g_{k+1}$, which follows from local $L^2$-orthogonality.
\begin{lemma}[Low lemma]\label{lem:low}
There is a constant $B_\eps\geq 1$, such that 
\[
  |g_k^{\mathrm{lo}}|\le B_\eps\,g_{k+1}.
\]
\end{lemma}
\begin{proof}
Write $\widetilde\eta_{\gamma_k}=\omega_{\gamma_k}*\eta_{k+1}$.
Since $F_{\gamma_k}^{k+1}=\sum_{{\gamma_{k+1}}\subset\gamma_k}F_{\gamma_{k+1}}^{k+1}$,
we have
\[
  g_k^{\mathrm{lo}}(x)
  =\sum_{\gamma_k}\int_{\mathbb R^3}
    \left|\sum_{{\gamma_{k+1}}\subset\gamma_k}
      F_{\gamma_{k+1}}^{k+1}(y)\right|^2
    \widetilde\eta_{\gamma_k}(x-y)\,dy .
\]
For each cap ${\gamma_{k+1}}$, Lemma \ref{lemma: pruned support} gives
\(
  \operatorname{supp}\widehat{F}_{\gamma_{k+1}}^{k+1}\subseteq C_\eps{\gamma_{k+1}} .
\) The function $\widetilde\eta_{\gamma_k}(x-\cdot)$ is Fourier supported
in the ball $B(0,2r_{k+1}^{-1})$.
Thus, multiplication by this function enlarges the support by $O(r_{k+1}^{-1})$. Since the length of the dilated caps are still $O_\eps(r_{k+1}^{-1})$, by local $L^2$-orthogonality, as in \cite[Lemma~14]{gm2}, we get
\[
  |g_k^{\mathrm{lo}}(x)|
  \lesssim_\eps \sum_{\gamma_k}\sum_{{\gamma_{k+1}}\subset\gamma_k}
    \int_{\mathbb R^3}|F_{\gamma_{k+1}}^{k+1}(y)|^2
       |\widetilde\eta_{\gamma_k}(x-y)|\,dy .
\]
By the pruning process, we have 
\(
  |F_{\gamma_{k+1}}^{k+1}|^2\le |F_{\gamma_{k+1}}^{k+2}|^2.
\)
By Lemma \ref{lemma: pruned support} we also have \(
  \operatorname{supp}\widehat{F}_{\gamma_{k+1}}^{k+2}\subset B_\eps{\gamma_{k+1}},\) and so by Lemma \ref{lemma: local constancy 1}, we have $$|F_{\gamma_{k+1}}^{k+2}|^2\lesssim|F_{\gamma_{k+1}}^{k+2}|^2*|\rho_{\gamma_{k+1}}|.$$ It follows that 
  $$|g_k^{\mathrm{lo}}(x)|\lesssim_\eps\sum_{\gamma_{k+1}}|F^{k+2}_{\gamma_{k+1}}|^2*|\rho_{\gamma_{k+1}}|*|\tilde\eta_{\gk}|(x).$$
  Now $|\widetilde\eta_{\gamma_k}|\le\omega_{\gamma_k}*|\eta_{k+1}|$,
and by the definition of $\omega_{\gamma_{k+1}}$, we have  $\omega_{\gamma_k}*|\rho_{\gamma_{k+1}}|*|\eta_{k+1}|
\lesssim_\eps\omega_{\gamma_{k+1}}$. Therefore,
\[
  |g_k^{\mathrm{lo}}(x)|
  \lesssim_\eps \sum_{\gamma_{k+1}} (|F_{\gamma_{k+1}}^{k+2}|^2*\omega_{\gamma_{k+1}})(x)
  =g_{k+1}(x),
\]
which concludes the proof.
\end{proof}
\subsection{A partition of the spatial domain}
We use the same indexing throughout the pruning construction. Fix dyadic
$\alpha,\beta>0$ and recall that $d_k=2A^{m-k}$, where $A=A_\eps$
is the pruning constant. Following \cite[Definition~13]{gm2}, for $k=m-1,\ldots,1$ define
\[
  \Lambda_k
  :=\left\{x\in B_R\setminus\bigcup_{\ell=k+1}^{m-1}\Lambda_\ell
      : g_k(x)>d_k\beta\right\}.
\]
Define the low set by
\[
  \Lambda_0:=B_R\setminus\bigcup_{k=1}^{m-1}\Lambda_k.
\]
Thus $B_R=\bigsqcup_{k=0}^{m-1}\Lambda_k$.
\begin{lemma}[Pruning lemma]\label{lemma: error}
Let \(0\le k\le m-1\). On \(\Lambda_k\cap\U\), we have
\(|F-F^{k+1}|\le\alpha/2\).
\end{lemma}

\begin{proof}
Fix \(x\in\Lambda_k\cap\U\), a scale \(k<j\le m\), and a cap \(\gamma_j\).
For each discarded packet \(T\), choose \(y_T\) attaining
\(\|\psi_T^{1/2}F_{\gamma_j}^{j+1}\|_\infty>\lambda_j\). Then
\[
 |F_{\gamma_j}^{j+1}(x)-F_{\gamma_j}^{j}(x)|
 \le \lambda_j^{-1}
 \sum_{T\in\mathbb T_{\gamma_j}\setminus\mathbb T_{\gamma_j}^{\mathrm g}}
 \psi_T(x)^{1/2}\psi_T(y_T)|F_{\gamma_j}^{j+1}(y_T)|^2.
\]

First consider the terms with \(y_T\notin x+R^\delta\gamma_j^*\).
If the centre of \(T\) lies in \(x+\tfrac12 R^\delta\gamma_j^*\), then
\(\psi_T(y_T)\lesssim_\eps R^{-10}\) by rapid decay. For tiles with
centres outside this smaller box, the sum of \(\psi_T(x)^{1/2}\) is
\(O_\eps(R^{-10})\). Since \(\sum_T\psi_T(x)^{1/2}\lesssim1\) and
\(0\le\psi_T\le1\), the contribution of the far terms for this cap is
\(\lesssim_\eps\lambda_j^{-1}R^{-10}\|F_{\gamma_j}^{j+1}\|_\infty^2\).
By Cauchy--Schwarz, Bernstein's inequality, and \eqref{eqn: energy bound},
\[
 \|F_{\gamma_j}^{j+1}\|_\infty^2
 \le \Bigl(\sum_{\gamma\subset\gamma_j}\|F_\gamma\|_\infty\Bigr)^2
 \lesssim R^{-5/2+(m-j)\eps}
          \sum_{\gamma\subset\gamma_j}\|F_\gamma\|_2^2
 \lesssim R^{1/2+(m-j)\eps}\alpha^2.
\]
Recall that \(\alpha^2\lesssim R^{1/2}\beta\) on \(\U\) and
\(\lambda_j=A d_j\beta/\alpha\), with \(d_j\ge1\).
Since \((m-j)\eps\le1/10\) and there are \(O(R^{1/2})\) caps at scale
\(j\), the far terms summed over all \(\gamma_j\) contribute
\(O_\eps(A^{-1}R^{-8}\alpha)\).

For the terms with \(y_T\in x+R^\delta\gamma_j^*\), local constancy and
the definition of \(\omega_{\gamma_j}\) give
\[
 |F_{\gamma_j}^{j+1}(y_T)|^2
 \lesssim (|F_{\gamma_j}^{j+1}|^2*|\rho_{\gamma_j}|)(y_T)
 \le (|F_{\gamma_j}^{j+1}|^2*\omega_{\gamma_j})(x).
\]
Using \(\sum_T\psi_T(x)^{1/2}\lesssim1\), summing over caps, and adding
the far contribution, we obtain
\[
 \sum_{\gamma_j}|F_{\gamma_j}^{j+1}(x)-F_{\gamma_j}^{j}(x)|
 \lesssim_\eps \lambda_j^{-1}g_j(x)+A^{-1}R^{-8}\alpha.
\]
By the definition of \(\Lambda_k\), we have \(g_j(x)\le d_j\beta\) for
\(k<j<m\). At \(j=m\), we have \(g_m(x)<2\beta=d_m\beta\) since
\(x\in\U\). Telescoping therefore gives
\[
 |F(x)-F^{k+1}(x)|
 \le \sum_{j=k+1}^{m}|F^{j+1}(x)-F^j(x)|
 \le \frac{D_\eps m}{A}\,\alpha
\]
for a constant \(D_\eps\) independent of \(A\). Taking
\(A\ge2D_\eps m\) proves the claim.
\end{proof}
\begin{lemma}
    [High-dominance on $\Lambda_k$]\label{lemma: high dom}
    Let $k\in\{1,\dots,m-1\}$. On each $\Lambda_k\cap\U$, we have $g_k\leq 2|g_k^{\mathrm{hi}}|$.
\end{lemma}
\begin{proof}
    This is an immediate consequence of the low lemma. Let us fix a point $x\in\Lambda_k\cap\U$. By the definitions of $\Lambda_k$ and $\U$, we have $$g_k(x)>d_k\beta,\quad g_{k+1}(x)\leq d_{k+1}\beta.$$
    Combining the two and using the definition of $d_k$, we get that $$g_{k+1}(x)<A^{-1}g_k(x)\leq (2B_\eps)^{-1}g_k(x),$$ by choosing \(A\ge 2B_\varepsilon\). By the low lemma and the above, we have 
    $$g_k(x)\leq |g_k^{\mathrm{lo}}(x)|+|g_k^{\mathrm{hi}}(x)|\leq B_\eps g_{k+1}(x)+|g_k^{\mathrm{hi}}(x)|<g_k(x)/2+|g_k^{\mathrm{hi}}(x)|,$$ from which the desired conclusion follows.
\end{proof}
\section{The high/low argument}
In this section we prove Proposition \ref{prop: level-set est}. Since $B_R=\bigsqcup_{k=0}^{m-1}\Lambda_k$, we have 
$$\alpha^{10}|w(\U)|=\alpha^{10}\sum_{k=0}^{m-1}|w(\Lambda_k\cap\U)|.$$ Since the number of summands is only $O(1/\eps)$, it suffices to bound the contribution of each $\Lambda_k$ by the desired right-hand side separately.
\subsection*{Contribution from $\Lambda_0$}
First, we observe that if $\Lambda_0\cap \U$ is non-empty, then $\alpha$ and $\beta$ must satisfy the following relation:
\begin{equation}
    \label{eqn: raised to 5}
    \alpha^{10}\lesssim_\eps R^{2+5\eps}\beta^5.
\end{equation}
Indeed, suppose that $x_0\in\Lambda_0\cap \U$. By the definition of $\U$, and Lemma \ref{lemma: error}, we have 
$$\alpha\leq|F(x_0)|\leq \alpha/2+|F^1(x_0)|\implies \alpha\leq 2|F^1(x_0)|.$$
Since the total number of $\gamma_0$ caps is $O(R^{2/5})$, applying Cauchy--Schwarz, we have $$\alpha^2\sim |F^1(x_0)|^2=|\sum_{\gamma_0}F^1_{\g_0}(x_0)|^2\lesssim R^{2/5}\sum_{\g_0}|F^1_{\g_0}(x_0)|^2.$$  One further application of Cauchy--Schwarz gives $$\sum_{\gamma_0}|F^1_{\gamma_0}(x_0)|^2\lesssim R^\eps\sum_{\gamma_0}\sum_{\gamma_1\subset\gamma_0}|F^1_{\gamma_1}(x_0)|^2\lesssim R^\eps\sum_{\gamma_1}|F^2_{\gamma_1}(x_0)|^2,$$ where we used that $|F^1_{\gamma_1}|\leq |F^2_{\gamma_1}|$.
By Lemma \ref{lemma: pruned support} and Lemma \ref{lemma: local constancy 1}, we have 
$$|F^2_{\gamma_1}(x_0)|^2\lesssim |F^2_{\gamma_1}|^2*\omega_{\gamma_1}(x_0).$$ 
Combining the steps above, it follows that $$\alpha^2\lesssim R^{2/5+\eps}g_1(x_0).$$
Finally, by the definition of the low set $\Lambda_0$, we have $g_1(x_0)<d_1\beta=2A^{m-1}\beta$, and \eqref{eqn: raised to 5} follows by raising the resulting estimate to the fifth power. 

Since $g_m\geq\beta$ on $\U$ and the weights $\omega_\gamma$
are even, we have
\[
  \beta w(\Lambda_0\cap\U)
  \leq \int_{B_R} g_m w
  = \sum_\gamma\int_{B_R} (|F_\gamma|^2*\omega_\gamma)\cdot w.
\]
By Lemma \ref{lemma: local constancy 1}, we have 
$$\int_{B_R}(|F_\gamma|^2*\omega_\g)\cdot w\lesssim \int(|F_\gamma|^2*\omega_\g)\cdot (|\rho_\g|*w_{B_R}),$$ where $w_{B_R}:=w\mathbf{1}_{B_R}$. It follows that 
\begin{equation}
    \label{eqn: low set step 2}
    \beta w(\Lambda_0\cap\U)\lesssim \sum_\g\||\rho_\g|*w_{B_R}\|_{L^\infty}\|\omega_\g\|_{L^1}\|F_\g\|_{L^2}^2.
\end{equation}
By Lemma \ref{lemma: omega L^1 norm}, $\|\omega_\g\|_{L^1}\lesssim_\eps R^{3\delta}$. On the other hand, by the rapid decay of $\rho_\g$, we have 
$$|\rho_\gamma(x)|\lesssim_N R^{-5/2}(1+R^{-1/2}|x\cdot n_\gamma|)^{-N}\all N\geq 1.$$
Here \(n_\gamma=\Gamma'(t_\gamma)/|\Gamma'(t_\gamma)|\). Next, we partition $B_R$ into the regions $$\{y\in B_R:lR^{1/2}\leq(x-y)\cdot n_\gamma<(l+1)R^{1/2}\},\quad l\in\mathbb{Z}.$$ Each region is an $R\times R\times R^{1/2}$ slab, which can be covered by $O(R^{1/2})$ many $R\times R\times 1$ slab. For all $x\in \R^3$, we thus get $$||\rho_\gamma|*w_{B_R}(x)|\lesssim R^{-5/2}\sum_{l\in\mathbb{Z}}(1+|l|)^{-2} R^{1/2}H(w)\lesssim R^{-2}H(w).$$
Using this in \eqref{eqn: low set step 2}, we obtain
\begin{equation*}
    \label{eqn: low set est}
    w(\Lambda_0\cap\U)\lesssim \beta^{-1}R^{-2+3\delta}H(w)\sum_\gamma\|F_\gamma\|_{L^2}^2.
\end{equation*}
Multiplying both sides by $\alpha^{10}$ and using \eqref{eqn: raised to 5} and $5\eps+3\delta\leq6\eps$, we get
$$\alpha^{10} w(\Lambda_0\cap\U)\lesssim_\eps R^{6\eps}\beta^4 H(w)\sum_\gamma\|F_\gamma\|_{L^2}^2,$$
which concludes this case.
\subsection*{Contribution from $\Lambda_k$} Cover the set $\Lambda_k\cap\U$ by $cr_k$-balls $B$ whose centres $\{x_B\}_B$ form a maximal $cr_k$-separated subset of $\Lambda_k\cap \U$, for some small constant $c>0$. Let $B_{r_k}$ be one such ball in the cover. By Lemma \ref{lemma: error}, we have $|F^{k+1}|\geq \alpha/2$ on $\Lambda_k\cap\U$.
Hence,
$$\alpha^4w(\Lambda_k\cap\U\cap B_{r_k})\lesssim\int_{B_{r_k}}|F^{k+1}|^4w.$$
Let $\chi_{B_{r_k}}:=\eta(r_k^{-1}(x_k-x))$, where $x_k$ denotes centre of the ball $B_{r_k}$. Since $\eta(0)>0$, for $c>0$ small enough, we get $\chi_{B_{r_k}}\gtrsim \mathbf{1}_{B_{r_k}}$. Applying Lemma \ref{lemma: crude nbhd ver} to the function $F^{k+1}\chi_{B_{r_k}}$, we get
$$\int_{B_{r_k}}|F^{k+1}|^4w\lessapprox H(w)r_k^{-4}\|F^{k+1}\chi_{B_{r_k}}\|_{L^2}^4.$$
 By Lemma \ref{lemma: pruned support}, the Fourier transform of each summand, namely $\widehat{F}^{k+1}_{\gk}*\widehat{\chi}_{B_{r_k}}$, is supported on an $O_\eps(1)$ dilate of the sumset $\gamma_k+B(0,r_k^{-1})$. Since each $\gamma_k$ has length $r_k^{-1}$, by $L^2$-orthogonality, we have $$\|\sum_{\gk}F^{k+1}_{\gk}\chi_{B_{r_k}}\|_{L^2}^2\lesssim\sum_{\gk}\|F^{k+1}_{\gk}\chi_{B_{r_k}}\|_{L^2}^2\lesssim|B_{r_k}|\sum_{\gk}|F^{k+1}_{\gk}|^2*|\eta_k|(x_k).$$
By the choice of $\omega_{\gk}$, it therefore follows that $$\|F^{k+1}\chi_{B_{r_k}}\|_{L^2}^2\lesssim |B_{r_k}|\sum_{\gk}|F^{k+1}_{\gk}|^2*\omega_{\gk}(x_k)=|B_{r_k}|g_k(x_k).$$ 
Combining the estimates obtained so far, we get 
$$\alpha^4w(\Lambda_k\cap \U\cap B_{r_k})\lessapprox H(w)r_k^{-1}|B_{r_k}|g_k(x_k)^2.$$ 
By the definition of $\Lambda_k$, we have $g_k(x_k)>d_k\beta$, and by Lemma \ref{lemma: high dom}, we have $g_k(x_k)\leq 2 |g_k^{\mathrm{hi}}(x_k)|$. Thus,
\begin{equation}
    \label{eqn: lambda k intermediate step}
    \alpha^4w(\Lambda_k\cap \U\cap B_{r_k})\lessapprox H(w)r_k^{2}\beta^{-2}|g_k^{\mathrm{hi}}(x_k)|^4.
\end{equation}
Since $g_k^{\mathrm{hi}}$ is Fourier supported in $B(0,C_\eps r_k^{-1})$, we can write $g_k^{\mathrm{hi}}=g_k^{\mathrm{hi}}*\phi_k,$ for some Schwartz function $\phi_k$ satisfying $\|\phi_k\|_{L^1}\lesssim 1$, $\widehat{\phi}_k=1$ on $B(0,C_\eps r_k^{-1})$, and $\supp{\widehat{\phi}_k}\subseteq B(0,2C_\eps r_k^{-1})$. Then,
$$|g_k^{\mathrm{hi}}(x_k)|^4=|g_k^{\mathrm{hi}}*\phi_k(x_k)|^4\lesssim\|\phi_k\|_{L^1}^3\int |g_k^{\mathrm{hi}}(y)|^4|\phi_k(x_k-y)|\dd{y}\lesssim\int |g_k^{\mathrm{hi}}(y)|^4|\phi_k(x_k-y)|\dd{y}.$$ 
Summing over all $B$ in the covering, and using the rapid decay of $\phi_k$, we have
$$\sum_{B}|\phi_k(x_B-y)|\lesssim\sum_{B}r_k^{-3}(1+r_k^{-1}|x_B-y|)^{-10}\lesssim r_k^{-3}\sum_{n\in\mathbb{N}}n^{-10}\lesssim r_k^{-3},$$
where we used the fact that the centres $x_B$ are $cr_k$-separated. Using the above in \eqref{eqn: lambda k intermediate step}, we get
$$\alpha^4w(\Lambda_k\cap\U)\lesssim_\eps (\log R) H(w)r_k^{-1}\beta^{-2}\int|g_k^{\mathrm{hi}}|^4.$$
Now we apply the high lemma to the right-hand side above: 
$$\int |g_k^{\mathrm{hi}}|^4\lesssim_\eps R^{8\eps} r_k\sum_{\gamma_k}\|F^{k+1}_{\gamma_k}\|_{L^8}^8.$$
By Lemma \ref{lemma: pruning bound}, we have 
$$\sum_{\gk}\|F^{k+1}_{\gk}\|_{L^8}^8\lesssim \sup_{\gk}\|F^{k+1}_{\gk}\|_{L^\infty}^6\sum_{\gk}\|F^{k+1}_{\gk}\|^2_{L^2}\lesssim_\eps R^{6\eps}(\beta/\alpha)^6\sum_{\gk}\|F^{k+1}_{\gk}\|_{L^2}^2,$$
and by Lemma \ref{lemma: unwinding}, we have
$$\sum_{\gk}\|F^{k+1}_{\gk}\|_{L^2}^2\lesssim_\eps\sum_\gamma\|F_{\g}\|_{L^2}^2.$$
Combining these estimates and using $(\log R)R^{8\eps+6\eps}\lesssim_\eps R^{15\eps}$, we get the required bound
$$\alpha^{10}w(\Lambda_k\cap\U)\lesssim_\eps R^{15\eps} H(w)\beta^4\sum_\g\|F_\g\|_{L^2}^2.$$

Summing the contributions from each $\Lambda_k$ completes the proof of Proposition \ref{prop: level-set est}, and hence Theorem \ref{thm: main}.
\bibliographystyle{plain}
\bibliography{citation}

@article {CLPY,
    AUTHOR = {Carbery, Anthony and Li, Zane Kun and Pang, Yixuan and Yung,
              Po-Lam},
     TITLE = {A weighted formulation of refined decoupling and inequalities
              of {M}izohata-{T}akeuchi-type for the moment curve},
   JOURNAL = {J. Geom. Anal.},
  FJOURNAL = {Journal of Geometric Analysis},
    VOLUME = {36},
      YEAR = {2026},
    NUMBER = {2},
     PAGES = {Paper No. 48, 60},
      ISSN = {1050-6926,1559-002X},
   MRCLASS = {42B25 (42B99)},
  MRNUMBER = {5005742},
MRREVIEWER = {Yakun\ Xi},
       DOI = {10.1007/s12220-025-02262-3},
       URL = {https://doi.org/10.1007/s12220-025-02262-3},
}

@article{cairo,
  title={A counterexample to the {Mizohata--Takeuchi} conjecture},
  author={Cairo, Hannah},
  journal={arXiv preprint arXiv:2502.06137},
  year={2025}
}

@article{cz,
  title={Power loss for the {Mizohata--Takeuchi} conjecture on ${C}^k$ convex hypersurfaces},
  author={Cairo, Hannah and Zhang, Ruixiang},
  journal={arXiv preprint arXiv:2512.08064},
  year={2025}
}

@article {ciw,
    AUTHOR = {Carbery, Anthony and Iliopoulou, Marina and Wang, Hong},
     TITLE = {Some sharp inequalities of {M}izohata-{T}akeuchi-type},
   JOURNAL = {Rev. Mat. Iberoam.},
  FJOURNAL = {Revista Matem\'atica Iberoamericana},
    VOLUME = {40},
      YEAR = {2024},
    NUMBER = {4},
     PAGES = {1387--1418},
      ISSN = {0213-2230,2235-0616},
   MRCLASS = {42B37 (42B10)},
  MRNUMBER = {4759602},
MRREVIEWER = {Ferit\ G\"urb\"uz},
       DOI = {10.4171/rmi/1463},
       URL = {https://doi.org/10.4171/rmi/1463},
}

@article{gm,
  title={Amplitude dependent wave envelope estimates for the cone in {$\mathbb{R}^3$}},
  author={Guth, Larry and Maldague, Dominique},
  journal={arXiv preprint arXiv:2206.01093},
  year={2022}
}

@article {gm2,
    AUTHOR = {Guth, Larry and Maldague, Dominique},
     TITLE = {Small cap decoupling for the moment curve in {${\mathbb R}^3$}},
   JOURNAL = {Anal. PDE},
  FJOURNAL = {Analysis \& PDE},
    VOLUME = {17},
      YEAR = {2024},
    NUMBER = {10},
     PAGES = {3551--3588},
      ISSN = {2157-5045,1948-206X},
   MRCLASS = {42B10 (11L07 53A04)},
  MRNUMBER = {4831728},
MRREVIEWER = {Chun-Kit\ Lai},
       DOI = {10.2140/apde.2024.17.3551},
       URL = {https://doi.org/10.2140/apde.2024.17.3551},
}

@article {bdg,
    AUTHOR = {Bourgain, Jean and Demeter, Ciprian and Guth, Larry},
     TITLE = {Proof of the main conjecture in {V}inogradov's mean value
              theorem for degrees higher than three},
   JOURNAL = {Ann. of Math. (2)},
  FJOURNAL = {Annals of Mathematics. Second Series},
    VOLUME = {184},
      YEAR = {2016},
    NUMBER = {2},
     PAGES = {633--682},
      ISSN = {0003-486X,1939-8980},
   MRCLASS = {11P05 (11N25)},
  MRNUMBER = {3548534},
MRREVIEWER = {Ben\ Joseph\ Green},
       DOI = {10.4007/annals.2016.184.2.7},
       URL = {https://doi.org/10.4007/annals.2016.184.2.7},
}

@article{roy,
  title={Uniform decoupling for convex curves},
  author={Roy, Hrit},
  journal={arXiv preprint arXiv:2505.02981},
  year={2025}
}

@article {gmw,
    AUTHOR = {Guth, Larry and Maldague, Dominique and Wang, Hong},
     TITLE = {Improved decoupling for the parabola},
   JOURNAL = {J. Eur. Math. Soc. (JEMS)},
  FJOURNAL = {Journal of the European Mathematical Society (JEMS)},
    VOLUME = {26},
      YEAR = {2024},
    NUMBER = {3},
     PAGES = {875--917},
      ISSN = {1435-9855,1435-9863},
   MRCLASS = {42B10},
  MRNUMBER = {4721026},
MRREVIEWER = {Malabika\ Pramanik},
       DOI = {10.4171/jems/1295},
       URL = {https://doi.org/10.4171/jems/1295},
}

@article {dgw,
    AUTHOR = {Demeter, Ciprian and Guth, Larry and Wang, Hong},
     TITLE = {Small cap decouplings},
      NOTE = {With an appendix by D. R. Heath-Brown},
   JOURNAL = {Geom. Funct. Anal.},
  FJOURNAL = {Geometric and Functional Analysis},
    VOLUME = {30},
      YEAR = {2020},
    NUMBER = {4},
     PAGES = {989--1062},
      ISSN = {1016-443X,1420-8970},
   MRCLASS = {42B10 (11L07 53A07)},
  MRNUMBER = {4153908},
MRREVIEWER = {Ruixiang\ Zhang},
       DOI = {10.1007/s00039-020-00541-5},
       URL = {https://doi.org/10.1007/s00039-020-00541-5},
}

@article {fgm,
    AUTHOR = {Fu, Yuqiu and Guth, Larry and Maldague, Dominique},
     TITLE = {Sharp superlevel set estimates for small cap decouplings of
              the parabola},
   JOURNAL = {Rev. Mat. Iberoam.},
  FJOURNAL = {Revista Matem\'atica Iberoamericana},
    VOLUME = {39},
      YEAR = {2023},
    NUMBER = {3},
     PAGES = {975--1004},
      ISSN = {0213-2230,2235-0616},
   MRCLASS = {42B15 (42B20)},
  MRNUMBER = {4603641},
       DOI = {10.4171/rmi/1393},
       URL = {https://doi.org/10.4171/rmi/1393},
}

@article {mo,
    AUTHOR = {Maldague, Dominique and Oh, Changkeun},
     TITLE = {On the small cap decoupling for the moment curve in {$\Bbb
              R^3$}},
   JOURNAL = {J. Funct. Anal.},
  FJOURNAL = {Journal of Functional Analysis},
    VOLUME = {291},
      YEAR = {2026},
    NUMBER = {8},
     PAGES = {Paper No. 111580, 26},
      ISSN = {0022-1236,1096-0783},
   MRCLASS = {42B25 (11L07 42B20)},
  MRNUMBER = {5080204},
       DOI = {10.1016/j.jfa.2026.111580},
       URL = {https://doi.org/10.1016/j.jfa.2026.111580},
}

@article{jo,
  title={Amplitude dependent wave envelope type estimates for moment curves and applications},
  author={Jeong, Sangwon and Oh, Changkeun},
  journal={arXiv preprint arXiv:2611.26581},
  year={2026}
}

@article {Jung,
    AUTHOR = {Jung, Hongki},
     TITLE = {A sharp {$L^{10}$} decoupling for the twisted cubic},
   JOURNAL = {J. Anal. Math.},
  FJOURNAL = {Journal d'Analyse Math\'ematique},
    VOLUME = {149},
      YEAR = {2023},
    NUMBER = {2},
     PAGES = {563--609},
      ISSN = {0021-7670,1565-8538},
   MRCLASS = {42B10 (11L07)},
  MRNUMBER = {4594401},
MRREVIEWER = {Emily\ Quesada-Herrera},
       DOI = {10.1007/s11854-022-0258-8},
       URL = {https://doi.org/10.1007/s11854-022-0258-8},
}

@book {stein_book,
    AUTHOR = {Stein, Elias M.},
     TITLE = {Harmonic analysis: real-variable methods, orthogonality, and
              oscillatory integrals},
    SERIES = {Princeton Mathematical Series},
    VOLUME = {43},
      NOTE = {With the assistance of Timothy S. Murphy,
              Monographs in Harmonic Analysis, III},
 PUBLISHER = {Princeton University Press, Princeton, NJ},
      YEAR = {1993},
     PAGES = {xiv+695},
      ISBN = {0-691-03216-5},
   MRCLASS = {42-02 (35Sxx 43-02 47G30)},
  MRNUMBER = {1232192},
MRREVIEWER = {Michael\ Cowling},
}
\end{document}